\documentclass[11pt]{amsart}
\usepackage[T1]{fontenc}
\usepackage{lmodern,amssymb,mathtools,microtype,booktabs,needspace,graphicx,array}
\usepackage[letterpaper,margin=1.08in]{geometry}
\usepackage{xcolor}
\usepackage[colorlinks=true,linkcolor=blue,citecolor=blue,urlcolor=blue]{hyperref}
\hypersetup{pdftitle={On projective varieties of degree less than their dimension},pdfauthor={Timofey Fedorov},pdfsubject={Complete intersections}}
\newtheorem{theorem}{Theorem}[section]
\newtheorem{proposition}[theorem]{Proposition}
\newtheorem{lemma}[theorem]{Lemma}

\newtheorem{maintheorem}{Theorem}

\newcommand{\CC}{\mathbb{C}}
\newcommand{\PP}{\mathbb{P}}
\newcommand{\OO}{\mathcal O}
\numberwithin{equation}{section}

\title{On projective varieties of degree less than their dimension}
\author{Timofey Fedorov}
\address{National Research University Higher School of Economics, Moscow, \mbox{Russia}.}
\email{tsfedorov@edu.hse.ru}
\date{}
\subjclass[2020]{Primary 14M10; Secondary 14N25,
14M07, 14E30, 14G17}
\keywords{Complete intersections, varieties of small degree,
normal bundles, flag bundles, extremal rays, Frobenius thickenings}
\begin{document}
\raggedbottom
\begin{abstract}
Let $X\subset\PP^N$ be a smooth irreducible nondegenerate projective
variety over an algebraically closed field of arbitrary characteristic.
We prove the conjecture of Barth and Ionescu: if $\deg X\le\dim X-1$,
then $X$ is a complete intersection unless it is projectively
equivalent to the Grassmannian $\operatorname{Gr}(2,5)$ embedded
in $\PP^9$ via the Pl\"ucker map.
\end{abstract}

\maketitle

\tableofcontents

\section*{Introduction}

In 1974, Hartshorne \cite{Hartshorne1974} conjectured that a smooth
irreducible subvariety $X\subset\PP^N$ over an algebraically closed
field is a complete intersection whenever
$\dim X>2\operatorname{codim}X$.
A theorem of Hartshorne \cite[Theorem~3.3]{Hartshorne1974} asserts
that for any fixed degree $d$, every smooth irreducible complex
projective variety of degree $d$ and sufficiently large dimension
is a complete intersection.
A proof of the same result valid in arbitrary characteristic
is given by Erman, Sam and Snowden
\cite[Theorem~1.1 and Remark~1.2]{ErmanSamSnowden}
(see also the earlier work cited there).
Barth and Van de Ven proved that if $X$ is a smooth irreducible
nondegenerate complex projective variety of degree $d$ and
\[
 \dim X\ge\frac52 d(d-1),
\]
then $X$ is a complete intersection (see \cite{BarthICM}).

The conjecture of Barth and Ionescu, formulated in
\cite[Conjecture~3.5]{IonescuRusso}, predicts a stronger bound
on the degree in terms of the dimension.
It follows from the Fano case of Hartshorne's conjecture
(see also \cite[Corollary~11]{IonescuSmallDegree}).
The conjecture asserts that if $X$ is a smooth irreducible
nondegenerate complex projective variety with $\deg X\le\dim X-1$,
then $X$ is a complete intersection unless it is projectively
equivalent to the Pl\"ucker embedding
$\operatorname{Gr}(2,5)\subset\PP^9$.

Park \cite[Theorem~1.2 and Corollary~2.9]{Park}
proved that if $X$ is a smooth irreducible nondegenerate complex
projective variety with
\[
 \deg X\le \min\left\{\dim X-2,
 \sqrt[3]{\frac{(\dim X+2)^2}{2}}+2\right\},
\]
then $X$ is a complete intersection.
Thus, as $n=\dim X$ tends to infinity, the degree bound
of Barth and Van de Ven is of order $n^{1/2}$,
whereas Park's is of order $n^{2/3}$.

In this paper we prove the conjecture of Barth and Ionescu
over an algebraically closed field of arbitrary characteristic.

\Needspace{8\baselineskip}
\begin{maintheorem}\label{bi:thm:main}
Let $X\subset\PP^N$ be a smooth irreducible nondegenerate projective
variety over an algebraically closed field. Suppose that
\[
 \deg X\le\dim X-1.
\]
Then $X$ is a scheme-theoretic complete intersection unless it is
projectively equivalent to the Grassmannian $\operatorname{Gr}(2,5)$
embedded in $\PP^9$ via the Pl\"ucker map.
\end{maintheorem}

The degree bound in Theorem~\ref{bi:thm:main} is sharp:
for $n\ge3$, the product $\PP^1\times\PP^{n-1}$ in its Segre
embedding into $\PP^{2n-1}$ has dimension $n$ and degree $n$
but is not a complete intersection. The exceptional Grassmannian
$\operatorname{Gr}(2,5)\subset\PP^9$ has dimension six and degree
five and is not a complete intersection.

The geometric part of the proof concerns the normal bundle
$\mathcal N=N_{X/\PP^N}$ of a hypothetical counterexample
to Theorem~\ref{bi:thm:main}.
We first show that the projective bundle of $\mathcal N(-1)$
is Fano and use its extremal rays to prove that $\mathcal N(-1)$
is ample and that its full flag bundle is Fano as well.
In this argument and in the subsequent study of the extremal
rays of the full flag bundle, we use the Ionescu--Wi\'sniewski
dimension inequality for unsplit families of rational curves,
in its form valid in arbitrary characteristic
\cite[Proposition~2.1]{AndreattaOcchetta}
(see also \cite[Theorem~1.1]{Wisniewski}).

The key result of this part is Proposition~\ref{bi:prop:quotients},
which shows that in étale cohomology the total Chern class of
$\mathcal N$ factors as $\prod_{i=1}^c(1+a_i h)$, where
$c=\operatorname{codim}X$, $h=c_1(\OO_X(1))$ and
$1<a_1\le\cdots\le a_c$ are rational numbers with
$\prod_{i=1}^c a_i=\deg X$.
The proposition also asserts that for every morphism $f:D\to X$
from a smooth projective curve and every rank-$j$ quotient bundle
$Q$ of $f^*\mathcal N$, we have
$\deg Q\ge(a_1+\cdots+a_j)\deg f^*h$.

Using the bounds on the degrees of quotient bundles, we prove
that if $Y$ is an integral complete intersection of multidegree
$(a_1,\ldots,a_j)$, with $0\le j<c$, containing $X$ in its smooth
locus, then any hypersurface $H$ of degree at most $a_{j+1}$
containing $X$ but not $Y$ has degree exactly $a_{j+1}$.
Moreover, $Y\cap H$ is an integral complete intersection of
multidegree $(a_1,\ldots,a_{j+1})$ containing $X$ in its smooth
locus (Lemma~\ref{bi:lem:cut}).
We use different methods to find such hypersurfaces in
characteristic zero and in positive characteristic.

In characteristic zero, the integrality of the $a_i$ follows
from the integral Barth--Larsen theorem \cite{Larsen}.
The proof is based on a comparison of the dimensions of spaces
of global sections on $X$ and on complete intersections,
using Riemann--Roch and Kodaira vanishing.

In positive characteristic, we instead study the asymptotic
behavior of the dimensions of spaces of global sections on
Frobenius thickenings of $X$.
Let $D$ be the smooth curve obtained by intersecting $X$ with
a general linear subspace of $\PP^N$ of dimension $N-\dim X+1$.
Using Langer's results on strong semistability \cite{Langer},
we obtain an upper bound in terms of the Harder--Narasimhan
slopes of a sufficiently high Frobenius pullback of
$\mathcal N|_D$.
The formula for $c_1(\mathcal N)$ and the bounds on the degrees
of quotient bundles imply that the vector of these slopes,
normalized by the degree of the pullback of $\OO_D(1)$ and
counted with multiplicities, is majorized by $(a_1,\ldots,a_c)$.
By convexity and symmetry of the upper bound, we can replace
the normalized slopes by the $a_i$.
By comparing the resulting estimate with the Hilbert functions
of the homogeneous coordinate rings of Frobenius thickenings
of complete intersections, we construct defining equations
of $X$ of degrees $a_1,\ldots,a_c$ and thus show that all
the $a_i$ are integers.

Although the characteristic-zero case of Theorem~\ref{bi:thm:main}
follows from the positive-characteristic case by a standard
spreading-out argument, we give both proofs.

\subsection*{Notation and conventions}

The ground field $k$ is algebraically closed. We use Grothendieck's
convention for projectivizations. For a vector bundle $F$ on a
variety $V$, we denote by $\PP_V(F)$, or simply $\PP(F)$,
the projective bundle parametrizing hyperplanes in the fibres of $F$.
We denote its relative hyperplane line bundle by $\OO_{\PP(F)}(1)$.

For a vector bundle $F$ on an embedded projective variety
$V\subset\PP^N$, we write $F(m)=F\otimes\OO_V(m)$.
For a morphism $f:D\to V$ from a smooth projective curve,
$\deg f^*h$ denotes the degree of $f^*\OO_V(1)$, where
$h=c_1(\OO_V(1))$.

For a projective variety $V$, we write $N^1(V)_{\mathbb R}$
and $N_1(V)_{\mathbb R}$ for the real vector spaces of numerical
classes of Cartier divisors and of one-cycles, respectively.
We denote the closed cone of effective curves by
$\overline{\operatorname{NE}}(V)$ and write $\equiv$ for numerical
equivalence.

We denote étale cohomology by $H^j_{\mathrm{et}}(V,\mathbb Q_\ell)$,
where $\ell$ is a prime invertible in $k$. We suppress Tate twists
throughout. For a complex algebraic variety $V$, we denote singular
cohomology with integral and rational coefficients by
$H^j(V,\mathbb Z)$ and $H^j(V,\mathbb Q)$, respectively.

For a vector bundle $F$ on a smooth variety $V$, we regard
$c_j(F)$ as an element of $\operatorname{CH}^j(V)$, the Chow group
of cycles of codimension $j$ modulo rational equivalence.
We use the same notation for Chern classes and their images
in cohomology, and for integral cohomology classes and their
images in rational cohomology. For divisor classes, we also
use the same notation for their images in $N^1(V)_{\mathbb R}$.

For an integral projective variety $V$ and a product $\alpha$
of Chern classes of total codimension $\dim V$, we write
$\int_V\alpha=\deg(\alpha\cap[V])$, using rational coefficients
when necessary.

In characteristic $p>0$, for a smooth projective curve $D$,
we denote by $F_{D,l}:D^{(-l)}\to D$ the $l$th relative Frobenius
morphism from the inverse Frobenius twist of $D$.

Let $X\subset\PP^N$ be a smooth irreducible nondegenerate projective
variety of dimension $n$ and codimension $c$. Put
\[
 d=\deg X,\qquad h=c_1(\OO_X(1)),\qquad
 \mathcal N=N_{X/\PP^N},\qquad E=\mathcal N(-1).
\]

\medskip
\noindent\textbf{AI usage.}
The author used ChatGPT (OpenAI) to assist in drafting the manuscript,
checking arguments and references, and preparing the \LaTeX{} source.
The author is responsible for the final text, including its mathematical
claims, proofs, and references.

\medskip
\noindent\textbf{Acknowledgements.}
I am grateful to my advisor Serge Lvovski for his support and guidance.
The study has been funded within the framework of the HSE University Basic
Research Program (HSE-BR-2025-060).

\Needspace{10\baselineskip}
\section{Numerical reductions and positivity of the normal bundle}
\label{sec:numerical}

\subsection{Sectional genus and the anticanonical class}

\begin{lemma}\label{bi:lem:genus}
Let $X\subset\PP^{n+c}$ be a smooth irreducible nondegenerate
projective variety over an algebraically closed field, with
$c\ge2$ and $d=\deg X\le n-1$. Put $h=c_1(\OO_X(1))$ and
$E=N_{X/\PP^{n+c}}(-1)$. Then $X$ is Fano, contains a line,
and there exists an integer $s\ge2$ such that
\[
 c_1(E)\equiv sh,\qquad -K_X\equiv(n+1-s)h,
 \qquad 2s\le d.
\]
Moreover, if $d-1=mc+\epsilon$ with $0\le\epsilon<c$, then
\begin{equation}\label{bi:eq:castelnuovo}
 cs\le d+c-2+
 \frac{(c-2)^2/4-(\epsilon-c/2)^2}{d}.
\end{equation}
If $s=2$, then $X$ is a complete intersection of two quadrics or
is projectively equivalent to $\operatorname{Gr}(2,5)\subset\PP^9$.
If $s\ge3$, then $d\ge2c+2$ and $n\ge2c+3$.
\end{lemma}

\begin{proof}
Nondegeneracy gives $c+1\le d\le n-1$, so $n\ge c+2$.
By Barth's theorem
\cite[Theorem~2.2(a) and the subsequent Remark~2]{Hartshorne1974},
we have $H^2_{\mathrm{et}}(X,\mathbb Q_\ell)=\mathbb Q_\ell h$
for every prime $\ell$ invertible in $k$.
Consequently, the space of numerical divisor classes
$N^1(X)_{\mathbb R}$ is generated by $h$.
Write $c_1(E)\equiv sh$ with $s\in\mathbb Q$. The normal sequence
and the Euler sequence give $-K_X\equiv(n+1-s)h$.
Let $D\subset\PP^{c+1}$ be a general curve section of $X$, and let $g$
be its genus. By Bertini's theorem, $D$ is smooth and irreducible,
and it is nondegenerate in $\PP^{c+1}$. Adjunction gives
\begin{equation}\label{bi:eq:genus}
 s=2+\frac{2g-2}{d}.
\end{equation}
Since $D$ is smooth and nondegenerate in $\PP^{c+1}$ with $c\ge2$,
it is not strange \cite[Ch.~IV, Theorem~3.9]{HartshorneAG}.
The Castelnuovo bound \cite[(16.1)]{FujitaBook} gives
\[
 g\le c\binom{m}{2}+m\epsilon.
\]
If $D$ is not linearly normal, applying the bound to the embedding
defined by $|\OO_D(1)|$ only improves the estimate.
Multiplying by $2c$, we obtain
\[
 2cg\le(d-1-c/2)^2-(\epsilon-c/2)^2.
\]
Substitution in \eqref{bi:eq:genus} gives \eqref{bi:eq:castelnuovo}.
Since $c\ge2$ and $d\ge c+1$, we also have
\[
 4g\le2cg\le(d-1-c/2)^2\le(d-2)^2.
\]
Thus $2s\le d\le n-1$ and
\[
 n+1-s\ge\frac{n+3}{2}.
\]
In particular, $X$ is Fano. Mori's bend-and-break theorem
\cite[Ch.~II, Theorem~5.14]{Kollar} gives a rational curve $L\subset X$
with $-K_X\cdot L\le n+1$. Since
$n+1-s>(n+1)/2$, we have $h\cdot L=1$, so $L$ is a line and
$s=c_1(E)\cdot L$ is an integer.
Since $d\ge3$, formula~\eqref{bi:eq:genus} gives $s\ge2$.

Suppose that $s=2$, so $g=1$. Let $S$ be a general smooth surface
section of $X$ containing $D$ in a flag of general linear sections.
By adjunction, $-K_S\equiv h|_S$, so $S$ is a smooth del Pezzo
surface and $\OO_S(-K_S)\simeq\OO_S(1)$.
The restriction sequences for $D\subset S$ and Serre duality give
$H^1(S,\OO_S(t))=0$ for every $t\in\mathbb Z$.
By induction on the dimension, using the restriction sequences,
Serre duality and Serre vanishing, we obtain
$H^1(T,\OO_T(t))=0$ for every member $T$ of the flag of
dimension at least two and every $t\in\mathbb Z$.
The restriction sequences in degree one then give
\[
 h^0(X,\OO_X(1))=n-1+h^0(D,\OO_D(1))=n+d-1.
\]
Thus
\[
 \Delta(X,\OO_X(1))=n+d-h^0(X,\OO_X(1))=1.
\]
Since $X$ is nondegenerate, we have
$n+c+1\le h^0(X,\OO_X(1))=n+d-1$, so $d\ge c+2\ge4$.
Since $4\le d\le n-1$, Fujita's classification of smooth polarized
varieties of $\Delta$-genus one
\cite[(6.5), (8.11)--(8.19)]{FujitaBook} shows that the image of
$X$ under the embedding defined by $|\OO_X(1)|$ is either
a complete intersection of two quadrics or the Pl\"ucker
Grassmannian $\operatorname{Gr}(2,5)\subset\PP^9$.
In the former case, $d=4$ and $c=2$, so the given embedding
is linearly normal. In the latter case, the secant variety of
$\operatorname{Gr}(2,5)$ is $\PP^9$ in every characteristic,
so it admits no isomorphic linear projection.

Suppose now that $s\ge3$. If $d\le2c+1$, the Castelnuovo bound gives
$g\le d-c-1$. Hence $2g-2\le2d-2c-4<d$, contrary to
\eqref{bi:eq:genus}. Thus $d\ge2c+2$ and $n\ge2c+3$.
\end{proof}

We denote the embedded tangent space to $X$ at a point $x$ by
$T_{X,x}$. The twisted Euler sequence and the normal sequence give
a surjection $\OO_X^{\oplus(N+1)}\twoheadrightarrow E$ and identify
$\PP_X(E)$ with the conormal variety
\[
 \mathcal C=\{(x,H)\in X\times(\PP^N)^*:T_{X,x}\subset H\}.
\]
Write $\pi:\mathcal C\to X$ and $\pi^\vee:\mathcal C\to(\PP^N)^*$
for the two projections. With our convention for projective bundles,
\[
 \OO_{\PP_X(E)}(1)\simeq(\pi^\vee)^*\OO_{(\PP^N)^*}(1).
\]

Under the assumptions of Lemma~\ref{bi:lem:genus},
put $t=n+1-2s$. On $\mathcal C=\PP_X(E)$ write
\[
 A=\pi^*h,\qquad B=c_1(\OO_{\PP_X(E)}(1)).
\]
Both $A$ and $B$ are nef, and $B$ is relatively ample over $X$.
Since $\mathcal C$ is a closed subvariety of $X\times(\PP^N)^*$,
$A+B$ is ample. The relative Euler sequence and the formula for
$K_X$ give
\begin{equation}\label{bi:eq:canonical-conormal}
 -K_{\mathcal C}\equiv tA+cB.
\end{equation}
Since $t\ge n+1-d\ge2$, the conormal variety $\mathcal C$
is Fano.

\subsection{Extremal rays of smooth Fano varieties}\label{sec:rays}

\begin{lemma}\label{bi:lem:ray}
Let $V$ be a smooth projective Fano variety over an algebraically closed
field, and let $R$ be an extremal ray of $\overline{\operatorname{NE}}(V)$.
Let $C$ be a rational curve in $R$ of minimal anticanonical degree.
There exists an integral closed subvariety $Z\subset V$ such that
\[
 \dim Z\ge -K_V\cdot C-1
 \quad\text{and}\quad [D]\in R
 \quad\text{for every integral curve }D\subset Z.
\]
In particular, if $f:V\to W$ is a morphism to a projective variety,
$H$ is an ample divisor on $W$, and $f^*H\cdot C>0$, then
$f|_Z$ is finite and $-K_V\cdot C\le\dim W+1$.
\end{lemma}

\begin{proof}
By the cone theorem \cite[Ch.~III, Theorem~1.2]{Kollar},
the cone of curves of $V$ is rational polyhedral and every
extremal ray is generated by a rational curve.
Let $\mathcal V$ be an irreducible component of
$\operatorname{RatCurves}^n(V)$ containing the point corresponding
to $C$. By extremality of $R$ and minimality of $-K_V\cdot C$,
the family $\mathcal V$ is unsplit.
Let $x$ be a general point of the union of the curves parametrized
by $\mathcal V$. Since $\mathcal V$ is unsplit, the curves of this
family containing $x$ sweep out a closed subset of $V$.
Let $Z$ be an irreducible component of maximal dimension of this
subset, with its reduced scheme structure.
By \cite[Proposition~2.1]{AndreattaOcchetta},
\[
 \dim Z\ge -K_V\cdot C-1,
\]
and by \cite[Ch.~II, Corollary~4.21]{Kollar},
the numerical class of every integral curve in $Z$ belongs to $R$.

If $f^*H\cdot C>0$, every curve in $Z$ has positive degree
with respect to $f^*H$, so $f|_Z$ is finite. Hence
$-K_V\cdot C-1\le\dim Z\le\dim W$.
\end{proof}

\subsection{Ampleness of the twisted normal bundle}

\begin{lemma}\label{bi:lem:ample}
Let $X\subset\PP^{n+c}$ be a smooth irreducible nondegenerate
projective variety of degree $d\le n-1$ over an algebraically
closed field, with $c\ge2$. Suppose that $X$ is neither a complete
intersection nor projectively equivalent to
$\operatorname{Gr}(2,5)\subset\PP^9$.
Write $h=c_1(\OO_X(1))$, $E=N_{X/\PP^{n+c}}(-1)$,
$c_1(E)\equiv sh$, and $t=n+1-2s$. Then $E$ is ample and
\[
 n\ge\max\{2c+3,3c-2\},\qquad cs\le d+c-2,\qquad t>c.
\]
\end{lemma}

\begin{proof}
By Lemma~\ref{bi:lem:genus}, the hypotheses imply $s\ge3$,
$n\ge2c+3$ and $t\ge2$. We first explain why $E$ is ample whenever
$t>c$. By \eqref{bi:eq:canonical-conormal}, $\mathcal C$ is Fano.
If $B$ is not ample, there exists an extremal ray $R$ of
$\overline{\operatorname{NE}}(\mathcal C)$ on which $B$ vanishes.
Since $A+B$ is ample, $A\cdot R>0$. Let $C_R$ be a rational curve
of minimal anticanonical degree in $R$. Formula
\eqref{bi:eq:canonical-conormal} gives
$-K_{\mathcal C}\cdot C_R=t(A\cdot C_R)\ge t$.
By Lemma~\ref{bi:lem:ray}, there is an integral subvariety
$Z\subset\mathcal C$ of dimension at least $t-1$ such that
the numerical class of every integral curve in $Z$ lies in $R$. The morphism $\pi^\vee$ is constant on $Z$, since
$B|_Z\equiv0$. Thus $Z$ lies in a fibre of $\pi^\vee$ and its image
under $\pi$ is contained in the contact locus of one hyperplane.
The projection $\pi$ is an isomorphism from the reduced fibre onto
the reduced contact locus. Zak's theorem on tangencies
\cite[Ch.~I, Corollary~1.8]{Zak} gives $\dim Z\le c-1$, a contradiction
if $t>c$. Therefore $B$, and hence $E$, is ample.

Assume first that $c\ge3$. By \eqref{bi:eq:castelnuovo},
$d\le n-1$, and $n\ge2c+3$, we have
\begin{align*}
 t=n+1-2s
 &\ge n+1-\frac{2(n+c-3)}{c}-\frac{(c-2)^2}{2cd}\\
 &\ge 2c-2-\frac{(c-2)^2}{2cd}>c.
\end{align*}
Thus $E$ is ample. On a line in $X$, the ample bundle $E$ splits
into line bundles of positive degree. Consequently $s\ge c$.
Using \eqref{bi:eq:castelnuovo} and $d\ge c+1$, we obtain
\[
 c^2\le cs\le d+c-2+\frac{(c-2)^2}{4d}
 <d+\frac{5c}{4}-2.
\]
In particular $d>(c-2)^2/4$. Since $cs$ is an integer,
\eqref{bi:eq:castelnuovo} now gives $cs\le d+c-2$. Hence
\[
 n\ge d+1\ge c^2-c+3\ge3c-2.
\]

For $c=2$, Lemma~\ref{bi:lem:genus} gives $cs=2s\le d$.
It remains to exclude $t=2$. Suppose that $t=2$.
Since $2s\le d\le n-1$, we have $2s=d=n-1$.
By \eqref{bi:eq:genus}, a general smooth curve section
$D\subset\PP^3$ has genus $(s-1)^2$. Thus $D$ attains
Castelnuovo's bound and, by
\cite[Ch.~IV, Theorem~6.4 and Remark~6.4.1]{HartshorneAG},
is a complete intersection of type $(2,s)$.
Hence so is $X$, contrary to our hypothesis.
\end{proof}

For $c=2$, Ran's theorem \cite[Theorem, part~(ii)]{Ran}
implies that $X$ is a complete intersection in arbitrary
characteristic provided that
$\det N_{X/\PP^{n+2}}\simeq\OO_X(v)$ for some $v\in\mathbb Z$.
Over $\CC$, this hypothesis follows from the integral
Barth--Larsen theorem (see also Park's Corollary~3.5 \cite{Park}).
For $c\ge3$, the bounds $d\ge2c+2$ and $n\ge2c+3$
over $\CC$ also follow from Park's Corollary~2.9 \cite{Park}.

\subsection{A nef divisor on the conormal variety}

\begin{lemma}\label{bi:lem:nef}
Let $X\subset\PP^{n+c}$ be a smooth irreducible nondegenerate
projective variety of degree $d\le n-1$ over an algebraically
closed field, with $c\ge3$. Suppose that $X$ is neither a complete
intersection nor projectively equivalent to
$\operatorname{Gr}(2,5)\subset\PP^9$.
Put $h=c_1(\OO_X(1))$, $E=N_{X/\PP^{n+c}}(-1)$, and let
$\pi:\PP_X(E)\to X$ be the projection. Then the divisor class
\[
 c_1(\OO_{\PP_X(E)}(1))-\eta\pi^*h
\]
is nef, where
\[
 \eta=\begin{cases}1/2,&c=3,\\1,&c\ge4.\end{cases}
\]
\end{lemma}

\begin{proof}
Write $c_1(E)\equiv sh$ and $t=n+1-2s$. By
Lemma~\ref{bi:lem:ample}, $B$ is ample on $\mathcal C=\PP_X(E)$,
$t>c$, and $cs\le n+c-3$.
Let $R$ be an extremal ray of $\overline{\operatorname{NE}}(\mathcal C)$
with $A\cdot R>0$, and choose a rational curve $C_R$ of minimal
anticanonical degree in $R$. Put $u=A\cdot C_R$, $v=B\cdot C_R$.
Both $u$ and $v$ are positive integers. Applying Lemma~\ref{bi:lem:ray}
to the projection $\pi:\mathcal C\to X$, we obtain
\begin{equation}\label{bi:eq:conormal-length}
 cv+tu=-K_{\mathcal C}\cdot C_R\le n+1.
\end{equation}
If $c\ge4$, the inequality $cs\le n+c-3$ implies $4s\le n+1$
(since $n\ge3$). Hence $2t\ge n+1$, and
\eqref{bi:eq:conormal-length} implies $u=1$.
If $c=3$, then $3s\le n$ and $3t\ge n+3$, so $u\le2$.
In both cases $v-\eta u\ge0$. Since $B-\eta A$ is also nef
on curves contracted by $\pi$, and the cone of curves of the
Fano variety $\mathcal C$ is generated by its extremal rays,
$B-\eta A$ is nef.
\end{proof}

\section{Chern class factorization and degrees of quotient bundles}
\label{sec:flag}

\begin{proposition}\label{bi:prop:quotients}
Let $X\subset\PP^{n+c}$ be a smooth irreducible nondegenerate
projective variety of degree $d\le n-1$ over an algebraically
closed field $k$, with $c\ge2$. Suppose that $X$ is neither a
complete intersection nor projectively equivalent to
$\operatorname{Gr}(2,5)\subset\PP^9$.
Put $h=c_1(\OO_X(1))$ and $\mathcal N=N_{X/\PP^{n+c}}$.
There exist rational numbers $1<a_1\le\cdots\le a_c$ such that
for every prime $\ell$ invertible in $k$,
\begin{equation}\label{bi:eq:chern-roots}
 c(\mathcal N)=\prod_{i=1}^c(1+a_i h)
 \quad\text{in }H^*_{\mathrm{et}}(X,\mathbb Q_\ell),
 \qquad d=\prod_{i=1}^c a_i.
\end{equation}
Moreover, for every morphism $f:D\to X$ from a smooth projective
curve and every rank-$j$ quotient bundle
$f^*\mathcal N\twoheadrightarrow Q$, where $1\le j\le c$,
\begin{equation}\label{bi:eq:quotient-bound}
 \deg Q\ge(a_1+\cdots+a_j)\deg f^*h.
\end{equation}
If $k=\CC$, the numbers $a_i$ are integers and $a_1\ge2$.
\end{proposition}

\begin{proof}
Put $E=\mathcal N(-1)$ and write $c_1(E)\equiv sh$,
$t=n+1-2s$. Let $p:W=\operatorname{Fl}_X(E)\to X$ be the full
flag bundle of quotients of $E$. Denote the universal flag by
\[
 p^*E=Q_c\twoheadrightarrow Q_{c-1}\twoheadrightarrow\cdots
 \twoheadrightarrow Q_1\twoheadrightarrow Q_0=0,
 \qquad \operatorname{rk}Q_j=j.
\]
Set $A=p^*h$, $B_j=c_1(\det Q_j)$ for $0\le j\le c$, and
$x_j=B_j-B_{j-1}$ for $1\le j\le c$. Thus $x_j$ is the first
Chern class of the line bundle $L_j=\ker(Q_j\to Q_{j-1})$.
We first consider the classes $A$, $B_j$ and $x_j$ in
$N^1(W)_{\mathbb R}$. In particular, $B_c\equiv sA$.

\smallskip
\noindent\textit{The Fano property of the flag bundle.}
The relative tangent bundle of $W\to X$ has a filtration
with line bundle factors $L_i\otimes L_j^*$ for $i<j$.
Hence
\[
 -K_W\equiv (n+1-cs)A+2\sum_{j=1}^{c-1}B_j.
\]
Let $\eta=0$ for $c=2$, and let $\eta$ be as in
Lemma~\ref{bi:lem:nef} for $c\ge3$.
For $1\le j<c$, let $q_j:\PP_W(Q_j)\to W$ be the projection.
By Lemmas~\ref{bi:lem:ample} and \ref{bi:lem:nef}, the divisor class
\[
 c_1(\OO_{\PP_W(Q_j)}(1))-\eta q_j^*A
\]
is nef. For every morphism $f:D\to W$ from a smooth projective
curve, the pullback of this class to $\PP_D(f^*Q_j)$ is nef,
and by the projective bundle formula its $j$th self-intersection
equals $\deg f^*(B_j-j\eta A)$.
Thus $B_j-j\eta A$ is nef.
We have
\begin{equation}\label{bi:eq:canonical-flag}
 \begin{aligned}
 -K_W&\equiv T A+2\sum_{j=1}^{c-1}(B_j-j\eta A),\\
 T&=n+1-cs+\eta c(c-1).
 \end{aligned}
\end{equation}
By Lemma~\ref{bi:lem:ample}, for $c=2$ we have $T=t\ge3$,
and for $c\ge3$ we have
\[
 T\ge4-c+\eta c(c-1)\ge c+1.
\]
Since $T>0$ and the sum in \eqref{bi:eq:canonical-flag}
is nef and relatively ample, $W$ is Fano.

\smallskip
\noindent\textit{Factorization of the total Chern class.}
Since $W$ is Fano and $A$ is nef but not numerically trivial,
there exists an extremal ray $R$ of
$\overline{\operatorname{NE}}(W)$ such that $A\cdot R>0$.
For any such ray $R$, let $C_R$ be a rational curve of minimal
anticanonical degree in $R$. By
\eqref{bi:eq:canonical-flag},
$-K_W\cdot C_R\ge T\ge c+1$. By Lemma~\ref{bi:lem:ray}, there exists an integral
subvariety $Z\subset W$ of dimension $m\ge c$ such that
the numerical class of every integral curve in $Z$ lies in $R$. The morphism $p|_Z:Z\to X$ is finite onto its image,
so $A|_Z$ is ample. Put
\[
 \beta_j(R)=\frac{x_j\cdot C_R}{A\cdot C_R}\in\mathbb Q,
 \qquad 1\le j\le c.
\]
For each $j$ we have $x_j|_Z\equiv \beta_j(R)A|_Z$.

Fix a prime $\ell$ invertible in $k$. Since $n\ge3c-2$ by
Lemma~\ref{bi:lem:ample}, Barth's theorem
\cite[Theorem~2.2(a) and the subsequent Remark~2]{Hartshorne1974}
gives
\[
 H^{2j}_{\mathrm{et}}(X,\mathbb Q_\ell)=\mathbb Q_\ell h^j,
 \qquad 1\le j<c.
\]
The self-intersection formula $c_c(\mathcal N)=dh^c$ in
$\operatorname{CH}^c(X)$, together with $\mathcal N=E(1)$,
implies that $c_c(E)$ is also proportional to $h^c$ in étale
cohomology. Thus
\[
 c_j(E)=u_jh^j\quad\text{in }H^{2j}_{\mathrm{et}}(X,\mathbb Q_\ell),
 \qquad
 u_j=\frac1d\int_X c_j(E)h^{n-j}\in\mathbb Q,
 \qquad 1\le j\le c,
\]
where $u_1=s$.

By the Whitney product formula, we have
\[
 p^*c(E)=\prod_{j=1}^c(1+x_j)
 \quad\text{in }\operatorname{CH}^*(W).
\]
Consequently,
\[
 \begin{aligned}
 u_j\int_Z A^m
 &=\int_Z c_j(p^*E)A^{m-j}\\
 &=e_j(\beta_1(R),\ldots,\beta_c(R))\int_Z A^m,
 \end{aligned}
 \qquad 1\le j\le c,
\]
where $e_j$ is the $j$th elementary symmetric polynomial.
The first equality follows by pairing the étale cohomology
class $c_j(p^*E)=u_jA^j$ with the cycle class of
$A^{m-j}\cap[Z]$ on $W$. The second follows from the Whitney
product formula and the numerical equivalences
$x_i|_Z\equiv\beta_i(R)A|_Z$.
Since $\int_Z A^m>0$, we have
\[
 \prod_{j=1}^c(z-\beta_j(R))
 =z^c-u_1z^{c-1}+\cdots+(-1)^cu_c.
\]
Thus the multiset of the numbers $\beta_j(R)$ is the same for
every extremal ray $R$ satisfying $A\cdot R>0$.
Write $\beta_1\le\cdots\le\beta_c$ for these numbers in
increasing order.

Since $E$ is ample, the positivity of Chern numbers
\cite[Theorem~3.1]{FultonLazarsfeld}, applied to general
$j$-dimensional linear sections of $X$, gives $u_j>0$
for $1\le j\le c$. Thus
$\prod_{j=1}^c(z+\beta_j)=z^c+u_1z^{c-1}+\cdots+u_c$
has no nonnegative real root, so $\beta_j>0$ for every $j$.

Put $a_j=\beta_j+1$. Since $\mathcal N=E(1)$, we obtain
\[
 c(\mathcal N)=\prod_{j=1}^c(1+a_jh)
 \quad\text{in }H^*_{\mathrm{et}}(X,\mathbb Q_\ell).
\]
Comparing the component of degree $2c$ with the self-intersection
formula gives $d=\prod_{j=1}^c a_j$.

To prove integrality when $k=\CC$, note that the Chern class identity
in \eqref{bi:eq:chern-roots} also holds in rational singular
cohomology by the comparison theorem.
The integral Barth--Larsen theorem \cite{Larsen} gives
$H^{2j}(X,\mathbb Z)=\mathbb Z h^j$ for $1\le j<c$.
Consequently $e_j(a_1,\ldots,a_c)\in\mathbb Z$ for $j<c$.
Since $e_c(a_1,\ldots,a_c)=d$, the numbers $a_i$ are rational
roots of a monic polynomial with integral coefficients and
hence are integers.

\smallskip
\noindent\textit{Bounds on the degrees of quotient bundles.}
We again consider $A$ and $B_j$ as numerical divisor classes.
For every extremal ray $R$ such that $A\cdot R>0$, we have
\[
 \frac{B_j\cdot C_R}{A\cdot C_R}
 =\sum_{i=1}^j\beta_i(R)\ge\sum_{i=1}^j\beta_i.
\]
If $A\cdot R=0$, then
\[
 (B_j-(\beta_1+\cdots+\beta_j)A)\cdot R
 =B_j\cdot R\ge0
\]
by nefness of $B_j$.
Since $W$ is Fano, we conclude that
\begin{equation}\label{bi:eq:flag-nef}
 B_j-(\beta_1+\cdots+\beta_j)A\text{ is nef for }1\le j\le c.
\end{equation}
Given a rank-$j$ quotient $f^*\mathcal N\twoheadrightarrow Q$
on a smooth projective curve $D$, complete the induced quotient
$f^*E\twoheadrightarrow Q\otimes f^*\OO_X(-1)$ to a full flag.
The corresponding morphism $D\to W$ pulls back $Q_j$ to
$Q\otimes f^*\OO_X(-1)$. Applying \eqref{bi:eq:flag-nef}, we obtain
\[
 \deg Q\ge(\beta_1+\cdots+\beta_j+j)\deg f^*h
 =(a_1+\cdots+a_j)\deg f^*h.
\]
\end{proof}

\section{Complete intersections containing \texorpdfstring{$X$}{X}}

The following lemma will be used in the proofs of
Theorem~\ref{bi:thm:main} in characteristic zero and in
positive characteristic.

\begin{lemma}\label{bi:lem:cut}
Let $X\subset\PP^N$ be a smooth irreducible projective variety over an
algebraically closed field, of dimension $n$ and codimension $c\le n$.
Put $h=c_1(\OO_X(1))$ and $\mathcal N=N_{X/\PP^N}$.
Suppose that there are real numbers $0<a_1\le\cdots\le a_c$
such that for every morphism $f:D\to X$ from a smooth projective
curve and every rank-$r$ quotient bundle $Q$ of $f^*\mathcal N$,
\begin{equation}\label{bi:eq:cut-hyp}
 \deg Q\ge (a_1+\cdots+a_r)\deg f^*h,
 \qquad 1\le r\le c.
\end{equation}
Let $0\le j<c$, and suppose that $Y\subset\PP^N$ is an integral
complete intersection containing $X$, of multidegree
$(a_1,\ldots,a_j)$, where $a_1,\ldots,a_j$ are integers. Suppose
also that $Y$ is smooth along $X$.
If a homogeneous polynomial $F$ of degree $m\le a_{j+1}$ vanishes on
$X$ but does not vanish identically on $Y$, then $a_{j+1}=m$ and
$Y\cap V(F)$ is an integral complete intersection smooth along $X$.
For $j=0$, the hypotheses on $Y$ mean that $Y=\PP^N$.
\end{lemma}

\begin{proof}
Put $a=a_{j+1}$ and $K=N_{X/Y}$, which is a vector bundle because
$Y$ is smooth along $X$. The normal sequence is
\[
 0\longrightarrow K\longrightarrow\mathcal N
 \longrightarrow\bigoplus_{i=1}^j\OO_X(a_i)\longrightarrow0.
\]
Let $f:D\to X$ be a morphism from a smooth projective curve and
let $f^*K\twoheadrightarrow Q$ be a nonzero quotient bundle.
Put $b=\operatorname{rk}Q$ and $S=\ker(f^*K\to Q)$.
The normal sequence induces an exact sequence
\[
 0\longrightarrow Q\longrightarrow f^*\mathcal N/S
 \longrightarrow\bigoplus_{i=1}^j f^*\OO_X(a_i)
 \longrightarrow0.
\]
Applying \eqref{bi:eq:cut-hyp} to the rank-$(j+b)$ quotient bundle
$f^*\mathcal N/S$ of $f^*\mathcal N$, we obtain
\[
 \deg Q\ge(a_{j+1}+\cdots+a_{j+b})\deg f^*h
 \ge ba\deg f^*h.
\]

Let $r\ge1$ be the order of vanishing of $F|_Y$ along $X$.
Since $X\subset Y$ is a regular immersion, the first nonzero symbol
of $F|_Y$ defines a nonzero section of
\[
 \operatorname{Sym}^r K^*\otimes\OO_X(m).
\]
The restriction of this section to a general smooth curve
section $D$ of $X$ is nonzero.

If $\operatorname{char} k=0$, put $D'=D$ and
$\rho=\operatorname{id}_D$.
If $\operatorname{char} k=p>0$, choose $l\ge0$ such that
the successive quotients of the Harder--Narasimhan filtration
of $F_{D,l}^*(K|_D)$ are strongly semistable
\cite[Theorem~2.7]{Langer}, and put $D'=D^{(-l)}$ and
$\rho=F_{D,l}:D'\to D$.
In either case, put $G=\rho^*(K|_D)$ and
$\delta=\deg(\rho^*\OO_D(1))$.

Applying the inequality for $\deg Q$ to the last
Harder--Narasimhan quotient of $G$, we see that all
Harder--Narasimhan slopes of $G$ are at least $a\delta$.
The induced filtration of
$\operatorname{Sym}^rG^*\otimes\rho^*\OO_D(m)$
has semistable graded factors of slopes at most $(m-ra)\delta$
(see \cite[Theorem~6.1]{Langer} in positive characteristic).
Since this bundle has a nonzero section, we have $m\ge ra$.
Together with $m\le a$, this gives $r=1$ and $m=a$.
The inequality for line bundle quotients of pullbacks of $K$
now gives nefness of $K(-a)$.

The first symbol of $F|_Y$ gives a nonzero homomorphism
$K(-a)\to\OO_X$, which is surjective by nefness of $K(-a)$.
Thus $Y'=Y\cap V(F)$ is a complete intersection of pure dimension
$N-j-1$, smooth along $X$.

Since $n\ge c>j$, every irreducible component of $Y'$ meets $X$. Since $X$ is irreducible
and $Y'$ is smooth along $X$, the scheme $Y'$ is irreducible
and generically reduced. Being a complete intersection, it is reduced.
\end{proof}

\section{Proof in characteristic zero}
\label{sec:charzero}

\begin{proof}[Proof of Theorem~\ref{bi:thm:main} in characteristic zero]
By the Lefschetz principle, we may assume that $k=\CC$.
We may also assume that $X$ is neither a complete intersection
nor projectively equivalent to $\operatorname{Gr}(2,5)\subset\PP^9$.
By Proposition~\ref{bi:prop:quotients}, there are integers
$2\le a_1\le\cdots\le a_c$ satisfying
\eqref{bi:eq:chern-roots} and \eqref{bi:eq:quotient-bound}.
Moreover, $n\ge c$ by Lemma~\ref{bi:lem:ample}.

Let $X_0\subset\PP^N$ be a smooth complete intersection of multidegree
$(a_1,\ldots,a_c)$. Then $X_0$ is Fano, as is $X$ by
Lemma~\ref{bi:lem:genus}.
By the comparison theorem, the Chern class identity in
\eqref{bi:eq:chern-roots} holds in rational singular cohomology.
Applying Riemann--Roch and Kodaira vanishing, we obtain
\begin{equation}\label{bi:eq:hilbert-zero}
 h^0(X,\OO_X(m))=h^0(X_0,\OO_{X_0}(m))\qquad(m\ge0).
\end{equation}

Suppose that we have chosen homogeneous polynomials
$F_1,\ldots,F_j$ of degrees $a_1,\ldots,a_j$, with $0\le j<c$,
defining an integral complete intersection $Y$ containing $X$
in its smooth locus. For $j=0$ put $Y=\PP^N$.
By the formula for the Hilbert series of a complete intersection
and \eqref{bi:eq:hilbert-zero}, we have
\[
 h^0(Y,\OO_Y(a_{j+1}))>
 h^0(X_0,\OO_{X_0}(a_{j+1}))=
 h^0(X,\OO_X(a_{j+1})).
\]
Since $Y$ is a complete intersection, there is a homogeneous
polynomial $F_{j+1}$ of degree $a_{j+1}$ vanishing on $X$ but not
on $Y$. By Lemma~\ref{bi:lem:cut}, its zero locus on $Y$ is again
an integral complete intersection smooth along $X$.

By induction, $X$ is contained in an integral complete intersection
of multidegree $(a_1,\ldots,a_c)$. Both varieties have dimension $n$
and hence coincide as schemes.
\end{proof}

\section{Proof in positive characteristic}
\label{sec:positive}

\subsection{An asymptotic estimate for global sections on Frobenius thickenings}

For a real number $u$ put $u_+=\max\{u,0\}$. If $p=\operatorname{char}k>0$
and $q=p^e$, the Frobenius power $I^{[q]}$ of an ideal $I$ is
the ideal generated by the $q$th powers of its elements. For a vector
bundle $G$, denote by $T_q^r(G)$ the homogeneous part of degree $r$
of the truncated symmetric algebra
\[
 \operatorname{Sym}(G)/(v^q:v\text{ a local section of }G).
\]
In a local frame of $G$ of rank $c$, the monomials with exponents
$0\le u_i<q$ and $\sum_{i=1}^c u_i=r$ form a basis of $T_q^r(G)$.

\begin{proposition}\label{bi:prop:thickening}
Let $X\subset\PP^N$ be a smooth irreducible projective variety over
an algebraically closed field of characteristic $p>0$, with dimension
$n\ge1$, codimension $c\ge1$, and degree $d$.
Put $h=c_1(\OO_X(1))$ and $\mathcal N=N_{X/\PP^N}$.
Suppose that there are real numbers $0<a_1\le\cdots\le a_c$ with
\[
 d=\prod_{i=1}^c a_i,\qquad c_1(\mathcal N)\equiv
 \left(\sum_{i=1}^c a_i\right)h,
\]
and such that for every morphism $f:D\to X$ from a smooth projective
curve and every rank-$j$ quotient bundle $Q$ of $f^*\mathcal N$,
$\deg Q\ge(a_1+\cdots+a_j)\deg f^*h$ for $1\le j\le c$.
For each $q=p^e$ let $Z_q\subset\PP^N$ be the closed subscheme
with ideal sheaf $\mathcal I_X^{[q]}$.
Then for every real number $\lambda\ge0$,
\begin{equation}\label{bi:eq:asymptotic-bound}
 \limsup_{e\to\infty}q^{-N}
 h^0(Z_q,\OO_{Z_q}(\lfloor q\lambda\rfloor))
 \le\frac1{N!}\sum_{L\subset\{1,\ldots,c\}}(-1)^{|L|}
 \left(\lambda-\sum_{i\in L}a_i\right)_+^N.
\end{equation}
\end{proposition}

\begin{proof}
\textit{The ideal-adic filtration.}
Since $X\subset\PP^N$ is a regular immersion, locally $\mathcal I_X$
is generated by a regular sequence $f_1,\ldots,f_c$ and
$\mathcal I_X^{[q]}$ by $f_1^q,\ldots,f_c^q$.
Thus
\begin{equation}\label{bi:eq:graded-frob}
 \operatorname{gr}^r_{\mathcal I_X}\OO_{Z_q}
 \simeq T_q^r(\mathcal N^*),\qquad 0\le r\le c(q-1).
\end{equation}
Consequently,
\begin{equation}\label{bi:eq:sections-sum}
 h^0(Z_q,\OO_{Z_q}(m))\le
 \sum_{r=0}^{c(q-1)}h^0(X,T_q^r(\mathcal N^*)(m)).
\end{equation}

\smallskip
\noindent\textit{Estimates on a curve section.}
Fix a flag
\[
 D=X_1\subset X_2\subset\cdots\subset X_n=X
\]
of general smooth linear sections, where $\dim X_i=i$.
Put $V=\mathcal N|_D$.
By Langer's theorem \cite[Theorem~2.7]{Langer}, there exists an integer
$l\ge0$ such that the Harder--Narasimhan filtration of $F_{D,l}^*V$
has strongly semistable graded factors. Divide their slopes by $p^l d$,
repeat each slope with its multiplicity, and list the resulting
rational numbers in increasing order as $b_1\le\cdots\le b_c$.
If $j$ is the rank of a quotient of $F_{D,l}^*V$ by a term of
its Harder--Narasimhan filtration, then by applying the hypothesis
on the degrees of quotient bundles to the composition
$D^{(-l)}\xrightarrow{F_{D,l}}D\hookrightarrow X$, we obtain
\[
 \sum_{i=1}^j b_i\ge\sum_{i=1}^j a_i.
\]
Let $r<s$ be two consecutive ranks of such quotients, including
the zero quotient. Then $b_{r+1}=\cdots=b_s$. Since the $a_i$
are nondecreasing, the partial-sum inequalities for $j=r$ and
$j=s$ imply the same inequality for every $r<j<s$.
Moreover, by the hypothesis
$c_1(\mathcal N)\equiv(\sum_{i=1}^c a_i)h$, we have
$\deg V=d\sum_{i=1}^c a_i$. Thus
\[
 \sum_{i=1}^c b_i
 =\frac{\deg(F_{D,l}^*V)}{p^l d}
 =\frac{\deg V}{d}
 =\sum_{i=1}^c a_i.
\]
Consequently,
\begin{equation}\label{bi:eq:majorization}
 \sum_{i=1}^j b_i\ge\sum_{i=1}^j a_i\quad(1\le j\le c),
 \qquad \sum_{i=1}^c b_i=\sum_{i=1}^c a_i,
\end{equation}
In particular, $b_1\ge a_1>0$.

For a vector bundle $G$ on a smooth projective curve $D'$, let
$P(G)$ be the sum of its positive Harder--Narasimhan slopes,
counted with multiplicities, or, equivalently, the maximum of $0$
and the degrees of all nonzero subbundles of $G$.
We have $h^0(D',G)\le\operatorname{rk}G+P(G)$ and, for any
filtration of $G$ with graded bundles $G_i$, we have
$P(G)\le\sum_i P(G_i)$.
For a vector bundle $G$ on $D$, we also have
\[
 P(G)\le p^{-l}P(F_{D,l}^*G).
\]

Let $U_1,\ldots,U_\nu$ be the strongly semistable
Harder--Narasimhan factors of $F_{D,l}^*V^*$.
The Harder--Narasimhan filtration induces a filtration of
$F_{D,l}^*T_q^r(V^*)$ whose nonzero graded bundles are
\[
 \bigotimes_{i=1}^\nu T_q^{r_i}(U_i),
 \qquad r_i\ge0,\quad \sum_{i=1}^\nu r_i=r,
\]
with zero terms omitted.
For a strongly semistable bundle $U$ on a smooth projective curve
and $T_q^s(U)\ne0$, we have
\[
 \mu(T_q^s(U))=s\mu(U),
\]
since the determinant character of the truncated symmetric power
representation is the determinant raised to the power
$s\operatorname{rk}T_q^s(U)/\operatorname{rk}U$.
Thus $T_q^s(U)$ is a quotient of the strongly semistable bundle
$U^{\otimes s}$ \cite[Theorem~6.1]{Langer} of the same slope,
and hence is strongly semistable.
Consequently, all the graded bundles of the induced filtration
are strongly semistable.
After twisting by $F_{D,l}^*\OO_D(z)$, the slopes of the graded
bundles, counted with their ranks as multiplicities, are
\[
 p^ld(z-b_1u_1-\cdots-b_cu_c),
 \qquad 0\le u_i<q,\quad \sum_{i=1}^c u_i=r.
\]
Applying the inequalities for $h^0(D,G)$ and $P(G)$ to
$G=T_q^r(V^*)(z)$, we obtain
\begin{equation}\label{bi:eq:curve-bound}
 h^0(D,T_q^r(V^*)(z))\le \operatorname{rk}T_q^r(V^*)+
 d\!\!\sum_{\substack{0\le u_i<q\\\sum u_i=r}}
 (z-b_1u_1-\cdots-b_cu_c)_+.
\end{equation}
For $z<0$, all the graded bundles have negative slopes, so
$h^0(D,T_q^r(V^*)(z))=0$.

\smallskip
\noindent\textit{The asymptotic estimate for Frobenius thickenings.}
Let $G=T_q^r(\mathcal N^*)$. By the vanishing for negative twists
on $D$ and the restriction sequences along the flag, we have
$H^0(X_i,G|_{X_i}(z))=0$ for $z<0$ and $1\le i\le n$.
Iterating the restriction sequences, we obtain for $m\ge0$
\[
 h^0(X,G(m))\le
 \sum_{\substack{\mathbf z\in\mathbb Z_{\ge0}^{n-1}\\
                 |\mathbf z|\le m}}
 h^0(D,G|_D(m-|\mathbf z|)),
 \qquad |\mathbf z|=\sum_{i=1}^{n-1}z_i.
\]
Combining \eqref{bi:eq:sections-sum} and \eqref{bi:eq:curve-bound}
and using $\sum_r\operatorname{rk}T_q^r(V^*)=q^c$, we obtain
\begin{align*}
 h^0(Z_q,\OO_{Z_q}(m))
 &\le q^c\binom{m+n-1}{n-1}\\
 &\quad+d\sum_{0\le u_1,\ldots,u_c<q}
 \sum_{\mathbf z\in\mathbb Z_{\ge0}^{n-1}}
 (m-|\mathbf z|-\textstyle\sum_{i=1}^c b_i u_i)_+.
\end{align*}
The double sum is convex and symmetric as a function of
$(b_1,\ldots,b_c)\in\mathbb R_{\ge0}^c$.
By \eqref{bi:eq:majorization} and Rado's theorem
\cite[Proposition~4.C.1]{MarshallOlkinArnold},
$(b_1,\ldots,b_c)$ belongs to the convex hull of the permutations
of $(a_1,\ldots,a_c)$. Hence replacing the $b_i$ by the $a_i$
can only increase the upper bound.

Put $m=\lfloor q\lambda\rfloor$. After division by $q^N$, the first
term tends to zero, and passage to the limit in the Riemann sum gives
\begin{align*}
 &\limsup_{e\to\infty}q^{-N}h^0(Z_q,\OO_{Z_q}(m))\\
 &\quad\le d\int_{[0,1]^c}\int_{\mathbb R_{\ge0}^{n-1}}
 \left(\lambda-\sum_{i=1}^c a_i x_i-\sum_{i=1}^{n-1}y_i\right)_+
 \,dy\,dx\\
 &\quad=\frac{d}{n!}\int_{[0,1]^c}
 \left(\lambda-\sum_{i=1}^c a_i x_i\right)_+^n\,dx\\
 &\quad=\frac1{N!}\sum_{L\subset\{1,\ldots,c\}}(-1)^{|L|}
 \left(\lambda-\sum_{i\in L}a_i\right)_+^N,
\end{align*}
where the last equality uses $d=\prod a_i$.
\end{proof}

\subsection{A complete intersection criterion}

\begin{proposition}\label{bi:prop:positive-ci}
Let $X\subset\PP^{n+c}$ be a smooth irreducible nondegenerate
projective variety over an algebraically closed field of characteristic
$p>0$, with $n\ge c\ge1$.
Put $h=c_1(\OO_X(1))$ and $\mathcal N=N_{X/\PP^{n+c}}$.
Suppose that there are real numbers $0<a_1\le\cdots\le a_c$ with
\[
 \deg X=\prod_{i=1}^c a_i,\qquad
 c_1(\mathcal N)\equiv\left(\sum_{i=1}^c a_i\right)h,
\]
and such that for every morphism $f:D\to X$ from a smooth projective
curve and every rank-$j$ quotient bundle $Q$ of $f^*\mathcal N$,
\[
 \deg Q\ge(a_1+\cdots+a_j)\deg f^*h,\qquad 1\le j\le c.
\]
Then the $a_i$ are integers and $X$ is a scheme-theoretic complete
intersection of multidegree $(a_1,\ldots,a_c)$.
\end{proposition}

\begin{proof}
Write $N=n+c$, let $S=k[x_0,\ldots,x_N]$ be the homogeneous
coordinate ring of $\PP^N$, and let $I\subset S$ be the saturated
homogeneous ideal of $X$.
By flatness of Frobenius on $S$, the ideals $I^{[q]}$ are
saturated for all $q=p^e$. Hence the restriction homomorphism
\begin{equation}\label{bi:eq:frob-injection}
 (S/I^{[q]})_m\longrightarrow H^0(Z_q,\OO_{Z_q}(m))
\end{equation}
is injective, where $Z_q$ is the closed subscheme of $\PP^N$
defined by $I^{[q]}$.

Suppose that we have chosen homogeneous polynomials
$F_1,\ldots,F_j\in I$ of degrees $a_1,\ldots,a_j$, with $0\le j<c$,
defining an integral complete intersection $Y$ containing $X$
in its smooth locus. For $j=0$, let $Y=\PP^N$. Put $J=(F_1,\ldots,F_j)$.
The numbers $a_1,\ldots,a_j$ are integers by the induction hypothesis.
We prove that there exists a homogeneous polynomial in $I\setminus J$
of degree at most $a_{j+1}$.

Choose a real number $\lambda>a_{j+1}$ so close to $a_{j+1}$ that
\[
 \lambda<a_{j+1}+a_1,\qquad
 \lfloor\lambda\rfloor=\lfloor a_{j+1}\rfloor,
\]
and $\lambda<a_i$ for every $i$ with $a_i>a_{j+1}$.
Suppose, to the contrary, that $I$ and $J$ agree in all degrees up to
$\lfloor\lambda\rfloor$. Then $I^{[q]}$ and $J^{[q]}$ agree in all
degrees up to $\lfloor q\lambda\rfloor$.
Set $m=\lfloor q\lambda\rfloor$. Since
$J^{[q]}=(F_1^q,\ldots,F_j^q)$ is generated by a regular sequence
of degrees $qa_1,\ldots,qa_j$, the formula for the Hilbert series
of a complete intersection gives
\begin{equation}\label{bi:eq:ci-limit}
 \lim_{e\to\infty}q^{-N}\dim_k(S/J^{[q]})_m
 =\frac1{N!}\sum_{L\subset\{1,\ldots,j\}}(-1)^{|L|}
 \left(\lambda-\sum_{i\in L}a_i\right)_+^N.
\end{equation}
By Proposition~\ref{bi:prop:thickening},
\eqref{bi:eq:frob-injection} and $(I^{[q]})_m=(J^{[q]})_m$,
the limit in \eqref{bi:eq:ci-limit} is at most the right-hand side
of \eqref{bi:eq:asymptotic-bound}.
However, by the choice of $\lambda$, subtracting the right-hand side
of \eqref{bi:eq:ci-limit} from that of \eqref{bi:eq:asymptotic-bound}
gives
\[
 -\frac{\#\{i:j<i\le c,\ a_i=a_{j+1}\}}{N!}
 (\lambda-a_{j+1})^N<0,
\]
a contradiction.

Thus there is a homogeneous polynomial $F_{j+1}\in I\setminus J$
of degree at most $\lfloor a_{j+1}\rfloor$. As $J$ is the saturated
ideal of $Y$, $F_{j+1}$ does not vanish identically on $Y$.
By Lemma~\ref{bi:lem:cut}, $a_{j+1}$ is an integer,
$\deg F_{j+1}=a_{j+1}$, and $Y\cap V(F_{j+1})$ is an integral
complete intersection containing $X$ in its smooth locus.

By induction, all the $a_i$ are integers and $X$ is contained
in an integral complete intersection of multidegree
$(a_1,\ldots,a_c)$. Both varieties have dimension $n$ and hence
coincide as schemes.
\end{proof}

\begin{proof}[Proof of Theorem~\ref{bi:thm:main} in positive characteristic]
We may assume that $X$ is neither a complete intersection
nor projectively equivalent to $\operatorname{Gr}(2,5)\subset\PP^9$.
Lemma~\ref{bi:lem:ample} gives $n\ge3c-2\ge c$.
Let $a_1,\ldots,a_c$ be the rational numbers given by
Proposition~\ref{bi:prop:quotients}.
Pairing the component of degree two of the Chern class identity
in \eqref{bi:eq:chern-roots} with the cycle class of any integral
curve $D\subset X$, we obtain
\[
 c_1(\mathcal N)\cdot D=(a_1+\cdots+a_c)(h\cdot D).
\]
Thus $c_1(\mathcal N)\equiv(a_1+\cdots+a_c)h$.
Together with $d=\prod_{i=1}^c a_i$ and
\eqref{bi:eq:quotient-bound}, this shows that the hypotheses of
Proposition~\ref{bi:prop:positive-ci} are satisfied.
Hence $X$ is a complete intersection of multidegree
$(a_1,\ldots,a_c)$.
\end{proof}

\bibliographystyle{amsplain}
\bibliography{barth_ionescu}
\end{document}